\documentclass[pdflatex,sn-basic,Numbered]{sn-jnl}

\usepackage{amsmath,amssymb,amsfonts,amsthm,mathtools}
\usepackage{microtype}

\theoremstyle{plain}
\newtheorem{thm}{Theorem}[section]
\newtheorem{lem}[thm]{Lemma}
\newtheorem{prop}[thm]{Proposition}
\newtheorem{cor}[thm]{Corollary}
\theoremstyle{remark}
\newtheorem{remark}[thm]{Remark}
\numberwithin{equation}{section}

\newcommand{\PH}{P_{\!H}}
\newcommand{\OO}{\mathcal{O}}
\newcommand{\QQ}{\mathcal{Q}}
\newcommand{\QQzero}{\mathcal{Q}_0}
\newcommand{\cl}{\operatorname{cl}}
\newcommand{\up}{\mathord{\uparrow}}
\newcommand{\DiamondU}[1]{\mathop{\Diamond}#1}
\newcommand{\Boxop}{\mathop{\Box}}

\begin{document}


\title[Scott topologies of spatial frames]{Scott topologies of spatial frames and co-sobriety of Hoare power spaces}

\author*[1]{\fnm{Xiaoquan} \sur{Xu}}\email{xiqxu2002@163.com}
\author[2]{\fnm{Wei} \sur{Ji}}\email{javeey@163.com}

\affil*[1]{\orgdiv{School of Computer Information Engineering}, \orgname{Nanchang Institute of Technology}, \orgaddress{\city{Nanchang}, \postcode{330044}, \country{China}}}
\affil[2]{\orgdiv{School of Mathematics and Statistics}, \orgname{Guilin University of Technology}, \orgaddress{\city{Guilin}, \postcode{541004}, \country{China}}}

\abstract{We study co-sobriety from the viewpoint of Scott topologies on spatial frames, especially frames of open sets. Our main order-theoretic construction starts with a complete lattice $P$. Complementation yields an order isomorphism from the full Smyth power poset of the lower space $\Omega P$---consisting of all compact saturated subsets, including the empty set, ordered by reverse inclusion---onto the underlying complete lattice of the spatial frame $L=\sigma(P)=\OO(\Sigma P)$. If $\omega(P)$ is countably based and $\Sigma P$ is not sober, this representation yields a spatial frame $L$ whose Scott space $\Sigma L$ is sober but not co-sober. Applying the construction to a known countable complete distributive lattice gives a countable $T_0$-space $Y$ such that $\Sigma\OO(Y)$ is sober but not co-sober. We then relate this frame-theoretic picture to Hoare power spaces. For every $T_0$-space $X$, $\PH(X)$ is coherent; hence the Wilker property of $\PH(X)$ implies its co-sobriety. Together with the transfer equivalence between co-sobriety of $\PH(X)$ and sobriety of $\Sigma\OO(X)$, this gives the quasi-Polish, hence Polish, positive result and shows that $\PH(\mathbb Q)$ is neither co-sober nor Wilker.}



\maketitle

\section{Introduction}\label{sec:intro}

Frames are complete lattices in which finite meets distribute over arbitrary joins, and spatial frames are precisely those represented as open-set lattices $\OO(X)$.  Thus spatial frames provide a natural meeting point of order theory and topology.  Their intrinsic topology is the Scott topology, and the sobriety of Scott spaces of frames has been studied extensively in domain theory and non-Hausdorff topology.  Recent results show, for example, that countably presented frames have sober Scott spaces, while countable generation alone does not prevent non-sobriety even for spatial frames \cite{XuFrames}.  In this paper we focus on the corresponding co-sobriety problem: how can co-sobriety behave on Scott spaces of spatial frames, and how is this behavior reflected by hyperspace constructions?

Co-sobriety was introduced by Escard\'o, Lawson and Simpson in connection with a dual form of the Hofmann--Mislove theorem \cite[Section~9]{EscardoLawsonSimpson}.  Sobriety and co-sobriety are genuinely different.  A sober space need not be co-sober, and a sober Scott space can fail to be co-sober \cite{WenXu,ShenWuXiZhao}.  More recently, complete Boolean algebras have also been shown to admit non-co-sober Scott spaces \cite{JiXuBoolean}.  These examples motivate asking for sharper separations inside order-theoretically natural classes such as spatial frames.

Our first main result gives such a separation.  Let $P$ be a complete lattice and let $\Omega P$ denote its lower space.  We prove that the full Smyth power poset of $\Omega P$, obtained by adjoining the empty set to its Smyth power poset and retaining the reverse-inclusion order, is order-isomorphic via complementation to the underlying complete lattice of the spatial frame
\[
   L=\sigma(P)=\OO(\Sigma P).
\]
When the lower topology $\omega(P)$ is countably based and $\Sigma P$ is not sober, the upper Vietoris topology on this full Smyth power poset is its Scott topology and the resulting Scott space is sober.  On the other hand, failure of co-sobriety transfers through its Smyth power subspace.  Consequently,
\[
   \Sigma\sigma(P)\text{ is sober but not co-sober}.
\]
Using the countable complete distributive lattice of Miao, Xi, Li and Zhao \cite{MiaoXiLiZhao}, we obtain a spatial frame with this property.  Equivalently, there is a countable $T_0$-space $Y$ for which $\Sigma\OO(Y)$ is sober but not co-sober.  The frame $\OO(Y)$ itself must be uncountable, in agreement with the recent theorem that every countable complete lattice has a co-sober Scott space \cite{XuJiLower}.

The second theme shows that the same open-set frames govern co-sobriety of Hoare power spaces.  For a $T_0$-space $X$, let $\PH(X)$ be the space of nonempty closed subsets with the lower Vietoris topology.  Xu and Ji proved the transfer equivalence
\[
   \PH(X)\text{ is co-sober}
   \quad\Longleftrightarrow\quad
   \Sigma\OO(X)\text{ is sober}
\]
\cite[Theorem~3.3]{XuJiMetric}.  Thus a hyperspace question is controlled exactly by Scott sobriety of a spatial frame.  We complement this transfer theorem by proving that $\PH(X)$ is coherent for every $X$.  Since every Wilker $T_0$-space is weakly co-sober \cite[Theorem~4.5]{ZhaoHeWang}, coherence upgrades this to
\[
   \PH(X)\text{ Wilker}\quad\Longrightarrow\quad\PH(X)\text{ co-sober}.
\]
This applies in particular to quasi-Polish bases and hence to Polish spaces.

The boundary of the positive result is already visible at the classical rational space.  He, Dong and Wang proved that $\Sigma\OO(\mathbb Q)$ is not sober \cite[Theorem~4.7]{HeDongWang}.  The transfer equivalence therefore gives that $\PH(\mathbb Q)$ is not co-sober, and the coherence--Wilker criterion then shows that it is not Wilker either.  This also complements the countable zero-dimensional metrizable example constructed in \cite{XuJiMetric}.

The paper is organized as follows.  Section~2 fixes the order-theoretic and topological conventions.  Section~3 develops the complement representation and proves the sober-but-non-co-sober spatial-frame theorem.  Section~4 derives the coherence--Wilker criterion for Hoare power spaces and places it beside the Scott/open-set transfer theorem.  Section~5 treats quasi-Polish spaces and the rational example.  Section~6 summarizes the order-theoretic picture.

\section{Preliminaries: Scott spaces, frames, and powerspaces}

Throughout, all spaces are assumed to be $T_0$ unless explicitly stated otherwise. Compactness includes no separation assumption, and ``countably based'' means second-countable. For a space $X$, let $\OO(X)$ and $\Gamma(X)$ denote its families of open and closed subsets. The specialization order is denoted by $\leq_X$; thus
\[
   x\leq_X y ~\Longleftrightarrow~ x\in\cl\{y\}.
\]
A nonempty closed set is irreducible if it is not the union of two proper closed subsets. A space is sober if every nonempty irreducible closed set is the closure of a unique point. A subset is saturated if it is an upper set for the specialization order. We write $\QQ(X)$ for the family of all nonempty compact saturated subsets of $X$. Following Xu, Wen and Xi \cite{XuWenXiSmyth}, the ordered set $(\QQ(X),\supseteq)$ is called the \emph{Smyth power poset} of $X$. We put
\[
   \QQzero(X)=\QQ(X)\cup\{\varnothing\}
\]
and call $(\QQzero(X),\supseteq)$ the \emph{full Smyth power poset} of $X$. When $\QQzero(X)$ is a complete lattice, we call it the \emph{full Smyth power lattice}.

A member $Q\in\QQ(X)$ is \emph{$k$-irreducible} if
\[
   Q=Q_1\cup Q_2,~ Q_1,Q_2\in\QQ(X),
\]
implies $Q=Q_1$ or $Q=Q_2$. The space $X$ is \emph{co-sober} if every $k$-irreducible $Q\in\QQ(X)$ is of the form $Q=\up x$ for a unique $x\in X$ \cite{EscardoLawsonSimpson}. Every Hausdorff space is co-sober.

A member $Q\in\QQ(X)$ is \emph{strongly $k$-irreducible} if
\[
   Q\subseteq Q_1\cup Q_2,~ Q_1,Q_2\in\QQ(X),
\]
implies $Q\subseteq Q_1$ or $Q\subseteq Q_2$. Following \cite{ZhaoHeWang}, a space is \emph{weakly co-sober} if every strongly $k$-irreducible compact saturated subset is the saturation of a point. A space is \emph{coherent} if the intersection of any two compact saturated subsets is compact. We shall use the following observation.

\begin{lem}\label{lem:coherent-strong}
If $X$ is coherent, then every $k$-irreducible member of $\QQ(X)$ is strongly $k$-irreducible.
\end{lem}
\begin{proof}
Let $K\in\QQ(X)$ be $k$-irreducible and suppose that $K\subseteq K_1\cup K_2$, where $K_1,K_2\in\QQ(X)$. Then
\[
 K=(K\cap K_1)\cup(K\cap K_2).
\]
Each intersection is compact and saturated by coherence. If one is empty, $K$ is contained in the other $K_i$. Otherwise $k$-irreducibility gives $K=K\cap K_i$ for some $i$, and again $K\subseteq K_i$.
\end{proof}

We also use Wilker's compact-cover condition. A space $X$ is \emph{Wilker} if, whenever a compact set $K$ is contained in the union of two open sets $U_1,U_2$, there exist compact sets $K_i\subseteq U_i$ such that $K\subseteq K_1\cup K_2$ \cite{Wilker1970}. Zhao, He and Wang proved that every Wilker $T_0$-space is weakly co-sober \cite[Theorem~4.5]{ZhaoHeWang}.

\subsection{Scott spaces, lower spaces, and spatial frames}

A subset $D$ of a poset is directed if it is nonempty and every two members have an upper bound in $D$. A set $U\subseteq P$ is Scott open if it is an upper set and intersects every directed subset whose supremum exists in $P$ and belongs to $U$. Write $\sigma(P)$ for the Scott topology and $\Sigma P=(P,\sigma(P))$. The lower topology $\omega(P)$ is generated by the subbase
\[
   \{P\setminus\up x:x\in P\},
\]
and $\Omega P=(P,\omega(P))$ denotes the corresponding lower space.

Unless another topology is explicitly specified, the full Smyth power poset $\QQzero(X)$ carries the upper Vietoris topology, whose basic open sets are
\[
   \Boxop U=\{K\in\QQzero(X):K\subseteq U\},~ U\in\OO(X).
\]
The subspace $\QQ(X)$, with the induced upper Vietoris topology, is the usual Smyth power space. Since $\Boxop\varnothing=\{\varnothing\}$, the Smyth power space is a closed subspace of $\QQzero(X)$.

We shall use three facts. First, for every complete lattice $P$, Wen and Xu proved
\begin{equation}\label{eq:WenXu-transfer}
   \Omega P\text{ is co-sober}
   ~\Longleftrightarrow~
   \Sigma P\text{ is sober}.
\end{equation}
They also proved that closed subspaces of co-sober spaces are co-sober and that co-sobriety of the Smyth power space implies co-sobriety of the original space \cite[pp.~48--52]{WenXu}. Second, if $X$ is sober and countably based, then the upper Vietoris topology on $\QQzero(X)$ is its Scott topology for the reverse-inclusion order, and $\QQzero(X)$ is sober in this topology \cite[Proposition~4.1 and its proof]{deBrechtKawai}. Finally, a \emph{frame} is a complete lattice in which finite meets distribute over arbitrary joins; it is \emph{spatial} if it is isomorphic to the frame of open subsets of a topological space.

\subsection{Hoare power spaces}

For $U\in\OO(X)$, put
\[
   \DiamondU{U}=\{F\in\Gamma(X)\setminus\{\varnothing\}:F\cap U\neq\varnothing\}.
\]
The \emph{Hoare power space} $\PH(X)$ is $\Gamma(X)\setminus\{\varnothing\}$ endowed with the lower Vietoris topology generated by the subbasic sets $\DiamondU{U}$. Its specialization order is inclusion. The lower powerspace including the empty set is sober by \cite[Proposition~3.1]{deBrechtKawai}; see also \cite[Section~6.3]{Schalk1993}. Its subspace of nonempty members is open, since it is $\DiamondU{X}$. Thus $\PH(X)$ is also sober. Further background on these constructions may be found in \cite{XuZhao2021}.

\section{Spatial frames and Scott co-sobriety}\label{sec:frames}

We begin with the order-theoretic part of the paper.  The objects of interest are spatial frames, viewed as complete lattices, and their Scott spaces.  The key bridge is that for a complete lattice $P$, the underlying ordered set of the frame $\sigma(P)=\OO(\Sigma P)$ can be represented by the full Smyth power poset of the lower space $\Omega P$.  This representation will allow sobriety and co-sobriety to be separated within the class of spatial frames.

We now turn to Scott spaces of open-set lattices. The first lemma records the lower-space facts needed in the transfer argument. The empty compact saturated set is included because the resulting hyperspace will be order-isomorphic to a full lattice of open sets.

\begin{lem}\label{lem:lower-complete}
Let $P$ be a complete lattice and put $X=\Omega P$. Then $X$ is sober and
\[
   \QQzero(X)=\{C\subseteq P:C\text{ is Scott closed}\}.
\]
\end{lem}

\begin{proof}
The specialization order of $X$ is the opposite of the order on $P$, so saturated subsets of $X$ are precisely lower subsets of $P$.

Suppose that $C$ is compact and saturated in $X$, and let $D\subseteq C$ be directed. If $\bigvee D\notin C$, then the subbasic open sets
\[
   \{P\setminus\up d:d\in D\}
\]
cover $C$. Indeed, otherwise some $c\in C$ would satisfy $d\leq c$ for every $d\in D$, and then $\bigvee D\leq c$ would put $\bigvee D$ in the lower set $C$. No finite subfamily can cover $C$: for finitely many $d_1,\ldots,d_n\in D$, directedness gives $d\in D$ above all $d_i$, and $d$ belongs to none of the corresponding subbasic opens. Hence $\bigvee D\in C$, so $C$ is Scott closed.

Conversely, let $C$ be a nonempty Scott closed subset of $P$ and suppose
\[
   C\subseteq\bigcup_{i\in I}(P\setminus\up x_i)
\]
is a cover by subbasic lower open sets with no finite subcover. For each nonempty finite $F\subseteq I$, choose $c_F\in C$ outside the corresponding finite union. Then $x_i\leq c_F$ for all $i\in F$, so
\[
   y_F=\bigvee_{i\in F}x_i\leq c_F.
\]
Since $C$ is lower, $y_F\in C$. The family $(y_F)$, ordered by inclusion of the finite index sets, is directed and has supremum $\bigvee_{i\in I}x_i$. Scott closedness places this supremum in $C$, but it belongs to none of the members of the cover, a contradiction. Alexander's subbase theorem therefore gives compactness. The empty set is both compact saturated and Scott closed. This proves the displayed equality.

It remains to prove sobriety of $X$. Let $A$ be a nonempty irreducible closed subset of $X$ and put $a=\bigwedge A$. Since the principal upper sets form a subbase for the closed sets of $X$,
\[
A=\bigcap\left\{
\bigcup_{x\in F}\up x:
F\subseteq P\text{ finite and }
A\subseteq\bigcup_{x\in F}\up x
\right\}.
\]
Whenever one of these finite unions contains $A$, irreducibility gives some $x\in F$ with $A\subseteq\up x$. Hence $x\leq z$ for every $z\in A$, so $x\leq a$ and $a\in\up x$. Thus $a$ belongs to every finite union occurring in the intersection and therefore $a\in A$. By definition of $a$, $A\subseteq\up a$, while the upper-set property of $A$ gives $\up a\subseteq A$. Hence $A=\up a$, the closure of $a$ in $X$. Uniqueness follows from $T_0$-ness.
\end{proof}

\begin{prop}[Complement representation]\label{prop:complement-representation}
Let $P$ be a complete lattice and put $X=\Omega P$ and $L=\sigma(P)=\OO(\Sigma P)$. Then complementation
\[
   c:(\QQzero(X),\supseteq)\longrightarrow (L,\subseteq),\qquad c(C)=P\setminus C,
\]
is an order isomorphism. In particular, the full Smyth power poset $\QQzero(X)$ is a complete lattice, hence a full Smyth power lattice. Consequently, $c$ is a homeomorphism between the Scott spaces of these two complete lattices.
\end{prop}

\begin{proof}
By Lemma~\ref{lem:lower-complete}, $\QQzero(X)$ is exactly the family of Scott-closed subsets of $P$, including the empty set. Thus complementation is a bijection from $\QQzero(X)$ onto $\sigma(P)$. Moreover, for $C,D\in\QQzero(X)$,
\[
   C\supseteq D
   ~\Longleftrightarrow~
   P\setminus C\subseteq P\setminus D.
\]
Hence $c$ is an order isomorphism, and therefore a Scott homeomorphism.
\end{proof}

\begin{thm}\label{thm:Scott-transfer}
Let $P$ be a complete lattice whose lower topology $\omega(P)$ is countably based. If $\Sigma P$ is not sober, then the spatial frame
\[
   L=\sigma(P)=\OO(\Sigma P)
\]
has a Scott space $\Sigma L$ that is sober but not co-sober.
\end{thm}

\begin{proof}
Set $X=\Omega P$. By Lemma~\ref{lem:lower-complete}, $X$ is sober and
\[
   \QQzero(X)=\{C\subseteq P:C\text{ is Scott closed}\}.
\]
Since $\Sigma P$ is not sober, the equivalence \eqref{eq:WenXu-transfer} shows that $X$ is not co-sober.

By Proposition~\ref{prop:complement-representation}, complementation gives an order isomorphism
\[
   (\QQzero(X),\supseteq)\cong (L,\subseteq),
\]
and hence a homeomorphism of their Scott spaces.

The space $X$ is sober and, by hypothesis, countably based. By \cite[Proposition~4.1 and its proof]{deBrechtKawai}, the upper Vietoris topology on $\QQzero(X)$ is its Scott topology and $\QQzero(X)$ is sober. Therefore $\Sigma L$ is sober.

To prove failure of co-sobriety, suppose first that the Smyth power space $\QQ(X)$ were co-sober. Co-sobriety of a Smyth power space reflects to the base \cite[pp.~48--52]{WenXu}, contradicting the fact that $X$ is not co-sober. Hence $\QQ(X)$ is not co-sober. Since $\QQ(X)$ is a closed subspace of $\QQzero(X)$ and closed subspaces of co-sober spaces are co-sober \cite[pp.~48--52]{WenXu}, the space $\QQzero(X)$ cannot be co-sober. The Scott homeomorphism $c$ now shows that $\Sigma L$ is not co-sober.

Finally, $L=\OO(\Sigma P)$ is the open-set lattice of a topological space, hence is a spatial frame.
\end{proof}

\begin{cor}\label{cor:spatial-frame}
There exists a spatial frame whose Scott space is sober but not co-sober.
\end{cor}

\begin{proof}
Miao, Xi, Li and Zhao constructed a countable complete distributive lattice $P$ whose Scott space is not sober \cite{MiaoXiLiZhao}. Since $P$ is countable, the lower topology $\omega(P)$ has a countable subbase and hence a countable base. Proposition~\ref{thm:Scott-transfer} applies.
\end{proof}

In this example the frame is already presented as the open-set lattice of a specific countable space.

\begin{cor}\label{cor:Scott-power}
There exists a countable $T_0$-space $Y$ such that $\Sigma\OO(Y)$ is sober but not co-sober.
\end{cor}
\begin{proof}
Take the countable complete lattice $P$ used in Corollary~\ref{cor:spatial-frame} and set $Y=\Sigma P$. Then $Y$ is countable and $\OO(Y)=\sigma(P)$. Proposition~\ref{thm:Scott-transfer} gives the conclusion.
\end{proof}

\begin{remark}\label{rem:countable}
The countability of the base $Y$ in Corollary~\ref{cor:Scott-power} does not imply the countability of its open-set lattice. In fact, the frame $L=\sigma(P)$ constructed above must be uncountable. Xu and Ji proved that every countable complete lattice has a co-sober Scott space \cite[Corollary~5.5]{XuJiLower}, whereas $\Sigma L$ is not co-sober. Thus a countable complete lattice whose Scott space is sober but not co-sober is ruled out by that result; it is not left as an open question here. For countable $P$, the sobriety of $\Sigma\sigma(P)$ also follows independently from \cite[Theorem~3.2]{MiaoXiJiaLiZhao}. The additional conclusion supplied by Proposition~\ref{thm:Scott-transfer} is the failure of co-sobriety.
\end{remark}

\section{Hoare power spaces through open-set frames}\label{sec:hoare}

The preceding section treats $\OO(X)$ as a spatial frame in its own right.  We now use the same open-set lattice to control co-sobriety of the Hoare power space.  The following transfer theorem, proved in \cite[Theorem~3.3]{XuJiMetric}, is the link between the two constructions.

\begin{thm}[Hoare/open-set transfer]\label{thm:Hoare-transfer}
For every $T_0$-space $X$,
\begin{equation}\label{eq:Hoare-transfer}
 \PH(X)\text{ is co-sober}
 \quad\Longleftrightarrow\quad
 \Sigma\OO(X)\text{ is sober}.
\end{equation}
\end{thm}

Thus Scott sobriety of the spatial frame $\OO(X)$ is exactly the order-theoretic condition governing co-sobriety of $\PH(X)$.  We next give an independent sufficient condition on the Hoare side.

The following structural property is built into the lower Vietoris semilattice operation.

\begin{thm}\label{thm:PH-coherent}
For every $T_0$-space $X$, the Hoare power space $\PH(X)$ is coherent.
\end{thm}

\begin{proof}
Put $Y=\PH(X)$ and consider
\[
   m:Y\times Y\longrightarrow Y,~ m(A,B)=A\cup B.
\]
For every $U\in\OO(X)$,
\[
\begin{aligned}
   m^{-1}(\DiamondU{U})
   &=\{(A,B):(A\cup B)\cap U\neq\varnothing\}\\
   &=(\DiamondU{U}\times Y)\cup(Y\times\DiamondU{U}),
\end{aligned}
\]
so $m$ is continuous.

Let $\mathcal K_1,\mathcal K_2\in\QQ(Y)$. Their product is compact. Since the specialization order on $Y$ is inclusion, each $\mathcal K_i$ is upward closed under inclusion. We claim that
\[
   m(\mathcal K_1\times\mathcal K_2)=\mathcal K_1\cap\mathcal K_2.
\]
Indeed, if $A\in\mathcal K_1$ and $B\in\mathcal K_2$, then $A,B\subseteq A\cup B$, and upward closedness gives $A\cup B\in\mathcal K_1\cap\mathcal K_2$. Conversely, if $C\in\mathcal K_1\cap\mathcal K_2$, then $C=m(C,C)$. Hence $\mathcal K_1\cap\mathcal K_2$ is a continuous image of a compact space and is therefore compact. It is saturated as an intersection of saturated sets. Thus $Y$ is coherent.
\end{proof}

\begin{remark}
The proof uses only the continuous binary join $A\vee B=A\cup B$ on $\PH(X)$. Thus coherence is intrinsic to the lower Vietoris semilattice structure and does not come from a separation or compactness property of the base space.
\end{remark}

\begin{prop}\label{prop:coherent-wilker}
Every coherent Wilker $T_0$-space is co-sober.
\end{prop}

\begin{proof}
By \cite[Theorem~4.5]{ZhaoHeWang}, every Wilker $T_0$-space is weakly co-sober. By Lemma~\ref{lem:coherent-strong}, in a coherent space every $k$-irreducible compact saturated set is strongly $k$-irreducible. Hence weak co-sobriety implies co-sobriety.
\end{proof}

Combining the preceding two results gives the main Hoare criterion.

\begin{thm}\label{thm:wilker-criterion}
Let $X$ be a $T_0$-space. If $\PH(X)$ is Wilker, then $\PH(X)$ is co-sober.
\end{thm}

Recall that an LCS-complete space is homeomorphic to a $G_\delta$ subspace of a locally compact sober space \cite[Definition~3.1]{deBrechtGoubaultJiaLyu}.

\begin{cor}\label{cor:lcs}
If $\PH(X)$ is LCS-complete, then $\PH(X)$ is co-sober.
\end{cor}

\begin{proof}
Every LCS-complete space is Wilker \cite[Theorem~8.2]{deBrechtGoubaultJiaLyu}. Apply Theorem~\ref{thm:wilker-criterion}.
\end{proof}

\section{Countably presented open-set frames and the metrizable boundary}

For quasi-Polish spaces, the spatial frame $\OO(X)$ is countably presented and has a sober Scott space; equivalently, the Hoare power space is co-sober.  We record the hyperspace formulation because the coherence--Wilker criterion gives it directly and also isolates the boundary at the rational space.

A quasi-Polish space is a countably based space whose topology is induced by a Smyth-complete quasi-metric \cite{deBrecht2013}. By de Brecht and Kawai's preservation theorem \cite[Theorem~3.5]{deBrechtKawai}, its lower powerspace including the empty closed set is quasi-Polish. The nonempty members form an open subspace, and open subspaces of quasi-Polish spaces are quasi-Polish. Hence we have the following.

\begin{lem}\label{lem:PH-quasi}
If $X$ is quasi-Polish, then $\PH(X)$ is quasi-Polish.
\end{lem}

Since quasi-Polish spaces are LCS-complete \cite[Propositions~3.3 and~5.1]{deBrechtGoubaultJiaLyu}, Theorem~\ref{thm:wilker-criterion} yields the following consequence.

\begin{thm}\label{thm:quasi}
If $X$ is quasi-Polish, then the Hoare power space $\PH(X)$ is co-sober.
\end{thm}

\begin{proof}
By Lemma~\ref{lem:PH-quasi}, $\PH(X)$ is quasi-Polish. Hence it is LCS-complete and therefore Wilker. Theorem~\ref{thm:wilker-criterion} applies.
\end{proof}

There is also a direct derivation of Theorem~\ref{thm:quasi} from existing results: de Brecht and Kawai proved that $\Sigma\OO(X)$ is sober for quasi-Polish $X$ \cite[Corollary~8.6]{deBrechtKawai}, and \eqref{eq:Hoare-transfer} then applies. The argument above instead obtains the conclusion through the coherence--Wilker criterion, which is not restricted to quasi-Polish bases.

\begin{cor}\label{cor:Polish}
If $X$ is Polish, then $\PH(X)$ is co-sober.
\end{cor}

\begin{cor}\label{cor:omega-domain}
If $P$ is an $\omega$-continuous domain, then $\PH(\Sigma P)$ is co-sober.
\end{cor}

\begin{proof}
The Scott space of an $\omega$-continuous domain is quasi-Polish \cite{deBrecht2013}. Apply Theorem~\ref{thm:quasi}.
\end{proof}

The Polish conclusion cannot be extended to all metrizable spaces. Xu and Ji constructed a countable zero-dimensional metrizable space $M$ for which $\Sigma\OO(M)$ is not sober and $\PH(M)$ is not co-sober \cite[Theorem~5.2]{XuJiMetric}. The following consequence identifies the usual rational space as a specific example.

\begin{cor}[The rational space]\label{cor:nonWilker}
Let $\mathbb Q$ carry its usual topology. Then $\PH(\mathbb Q)$ is neither co-sober nor Wilker.
\end{cor}
\begin{proof}
He, Dong and Wang proved that $\Sigma\OO(\mathbb Q)$ is not sober \cite[Theorem~4.7]{HeDongWang}. The equivalence \eqref{eq:Hoare-transfer}, established in \cite[Theorem~3.3]{XuJiMetric}, implies that $\PH(\mathbb Q)$ is not co-sober. If it were Wilker, Theorem~\ref{thm:wilker-criterion} would make it co-sober, a contradiction.
\end{proof}

Thus a countable zero-dimensional metrizable base need not have a Wilker Hoare power space. The rational space is used here with its usual metrizable topology, not with the Scott topology of its usual linear order.

\section{Concluding remarks}

The main point of the paper is that Scott topology on spatial frames provides a common order-theoretic language for two apparently different co-sobriety phenomena.  Starting from a complete lattice $P$, complementation gives an order representation of the underlying complete lattice of the frame $\sigma(P)=\OO(\Sigma P)$ by the full Smyth power poset of the lower space $\Omega P$.  Under a countable-base hypothesis this representation preserves Scott sobriety while allowing co-sobriety to fail.  Hence Scott sobriety and Scott co-sobriety separate already inside the class of spatial frames.

This result is complementary to recent positive results for countably presented frames \cite{XuFrames} and to negative results for complete Boolean algebras \cite{JiXuBoolean}.  It also clarifies the role of cardinality: the base space $Y$ in Corollary~\ref{cor:Scott-power} is countable, whereas the spatial frame $\OO(Y)$ is necessarily uncountable because every countable complete lattice has a co-sober Scott space \cite{XuJiLower}.

On the hyperspace side, the frame $\OO(X)$ remains decisive through the equivalence between co-sobriety of $\PH(X)$ and sobriety of $\Sigma\OO(X)$.  The independent coherence theorem for Hoare power spaces turns the Wilker property into a practical sufficient condition for co-sobriety.  Quasi-Polish spaces lie on the positive side of this criterion, while the rational space gives a concrete metrizable boundary.  Thus the frame-theoretic and hyperspace parts are not separate themes: both are governed by how Scott topology interacts with order structure on lattices of open sets.

\section*{Statements and Declarations}
\noindent\textit{Funding.}
This research was supported by the National Natural Science Foundation of China (Nos.\ 12471070, 12071199, 12561083).

\noindent\textit{Competing interests.}
The authors have no relevant financial or non-financial interests to disclose.

\noindent\textit{Use of generative AI.}
During the preparation of this manuscript, the authors used ChatGPT (OpenAI) for language editing, presentation suggestions, literature cross-checking, and manuscript checking. The authors independently verified all mathematical arguments and references, revised the output as necessary, and take full responsibility for the final content.

\noindent\textit{Data availability.}
No data were used for the research described in this article.

\end{document}